\documentclass[12pt]{article}

\usepackage{ amssymb}

\usepackage{amsfonts}
\usepackage{amsthm}
\usepackage{amsmath}
\usepackage{comment}
\usepackage{tikz}
\usetikzlibrary{arrows.meta}

\usepackage{hyperref}
\usepackage{a4wide}

\DeclareMathOperator{\diam}{diam}
\DeclareMathOperator{\asdim}{asdim}
\DeclareMathOperator{\cdim}{cdim}
\newcommand{\dimN}{\dim_{\mathrm N}}

\newtheorem{theorem}{Theorem}
\newtheorem*{theorem*}{Theorem}
\newtheorem{lemma}{Lemma}
\newtheorem{corollary}{Corollary}
\newtheorem{definition}{Definition}

\newtheorem*{corollary*}{Corollary}
\theoremstyle{remark}

\theoremstyle{remark}
\newtheorem*{rem}{Remark}

\theoremstyle{remark}
\newtheorem{Rem}{Remark}

\usepackage{enumitem}

\newcommand{\mult}{\operatorname{mult}}
\newcommand{\mesh}{\operatorname{mesh}}
\newcommand{\trunc}{\operatorname{trunc}}
\newcommand{\UU}{\mathcal U}
\newcommand{\Z}{\mathbb Z}
\newcommand{\RR}{\mathcal R_e}
\newcommand{\g}{\gamma}
\newcommand{\rr}{\rho}

\usepackage{tikz}
\usetikzlibrary{arrows.meta}

\begin{document}

\title{On Optimal Multiplicity Constants for Asymptotic Dimension of Hyperbolic Spaces}
\author{V.  Metaftsis and P.  Tselekidis}
\date{}

\maketitle

\begin{abstract}
Let $G$ be an infinite hyperbolic group whose Cayley graph has $\delta$-slim triangles. We prove that, for every $R>2\delta$, the least $R$-multiplicity of a uniformly bounded cover of the Cayley graph is $\operatorname{asdim}G+1$.  For a general geodesic $\delta$-hyperbolic space,  its asymptotic dimension equals its $2\delta$-asymptotic dimension or exceeds it by one. We also show that, in any geodesic metric space, the uniform asymptotic dimension of the spheres about a basepoint differs from that of the space by at most one.  For proper visual hyperbolic spaces, this sphere dimension lies between the topological and Nagata dimensions of the boundary equipped with a visual metric.
\end{abstract}

\tableofcontents

\section{Introduction}

The asymptotic dimension of a metric space,  introduced by Gromov \cite{gromov} as a
coarse-geometric analogue of covering dimension, has emerged as one of the most
powerful invariants in geometric group theory.  Its importance stems in part from
Yu's theorem \cite{Yu}, which shows that groups of finite asymptotic dimension
satisfy the Novikov conjecture, and in part from its role as a bridge between
large-scale geometry and classical topology. A cornerstone of the theory is the
theorem of Buyalo and Lebedeva \cite{BL}, which identifies the asymptotic dimension
of a hyperbolic group $G$ with the covering dimension of its Gromov boundary:
\[
    \asdim G = \dim \partial G + 1.
\]
This identity is remarkable: it translates a coarse-geometric quantity, defined by
covering properties at arbitrarily large scales, into a purely topological invariant
of a compact space. It has since inspired a broad programme of relating asymptotic
dimension to boundary geometry, and has become an indispensable tool in the study of
hyperbolic groups and spaces.

In the present paper we study the asymptotic dimension of hyperbolic groups and,
more generally, of hyperbolic geodesic metric spaces, from the perspective of
\emph{optimal multiplicity constants}.

Despite this progress, a fundamental question has remained open:
\begin{center}
at
which scale does the asymptotic dimension of a hyperbolic group first become visible,
and how efficiently can it be detected?
\end{center} 
More precisely, given the standard
formulation of asymptotic dimension in terms of the function
\[
    f_Z(R) = \min_{\mathcal{U}}\, \mathrm{mult}_R(\mathcal{U}),
\]
where the minimum ranges over all uniformly bounded covers of $Z$, one knows that
$\asdim Z = \sup_{R>0} f_Z(R) - 1$. The question is whether this supremum is
attained at a specific, geometrically meaningful scale, and what controls it. For
hyperbolic groups, the hyperbolicity constant $\delta$ is the natural candidate. In
this paper we confirm this expectation in the strongest possible sense, and develop
a parallel theory for general hyperbolic geodesic spaces.

Our first main result gives an explicit sufficient scale determined solely by the hyperbolicity constant, beyond which the optimal multiplicity of a uniformly bounded cover recovers the asymptotic dimension of the group. Let $G$ be an infinite hyperbolic group with Cayley
graph $X$ admitting $\delta$-slim geodesic triangles, and let $n = \asdim G$.

\begin{theorem*}[see Theorem \ref{thm:main}]
For every $R > 2\delta$, one has $f_X(R) = n + 1$. In particular,
$f_X(2\delta + 1) = n + 1$.
\end{theorem*}

The significance of this theorem is twofold. First, it shows
that the full asymptotic dimension of a hyperbolic group is encoded at a \emph{single,
explicitly computable scale}, determined solely by the hyperbolicity constant. Second,
it provides a quantitative refinement of the Buyalo--Lebedeva theorem: rather than
inferring $\asdim G$ from the topology of $\partial G$ via a global limit, one can
read it off directly from the covering behaviour of $X$ at scale $2\delta + 1$. The
proof is geometric in nature: from any cover of $X$ with $R$-multiplicity $m$, we
construct an open cover of $\partial G \times [0,1]$ of ordinary multiplicity at
most $m$ and arbitrarily small mesh, and conclude via a classical lemma that
$\dim(\partial G \times [0,1]) \leq m - 1$. An appeal to the Buyalo--Lebedeva
theorem and the product formula for covering dimension then forces $m \geq n+1$.

Our second main result establishes an analogue of the Buyalo--Lebedeva theorem
valid for all geodesic metric spaces. In the hyperbolic setting, the Gromov boundary
$\partial G$ and the sphere family $\{S_n(e)\}$ are two faces of the same coin:
the boundary encodes the asymptotic behaviour of geodesic rays, which is roughly
the information carried by the spheres at large radii, and conversely the sphere
family approximates the boundary in a coarse-geometric sense. The Buyalo--Lebedeva
theorem can thus be read as a statement about the sphere family, even though it is
classically stated in terms of $\partial G$. For a general geodesic metric space,
no Gromov boundary need exist, yet the sphere family remains a well-defined and
natural object. We prove that it still governs the asymptotic dimension:
\begin{theorem*}[see Theorem \ref{thm2.1}]
For any geodesic metric space $X$ and any basepoint $e \in X$,
\[
    \asdim\{S_n(e)\} \leq \asdim X \leq \asdim\{S_n(e)\} + 1.
\]
Moreover, both bounds are sharp, even in the one-ended case.
\end{theorem*}

This theorem is the natural generalisation of the Buyalo--Lebedeva theorem to the
non-hyperbolic setting, and we view it as one of the central contributions of this
paper. It asserts that the sphere family $\{S_n(e)\}$ is, up to an additive error of
at most one, a complete coarse-geometric invariant for the asymptotic dimension of
$X$. 

Finally, the interplay between Theorems 1 and 2 yields a third result, which
quantifies the role of the hyperbolicity constant in the detection of asymptotic
dimension for hyperbolic spaces.

\begin{theorem*}[see Theorem \ref{thm:2delta}]
Let $X$ be a geodesic $\delta$-hyperbolic metric space. Then
\[
    \operatorname{2\delta\text{-}asdim}\, X = \asdim X
    \quad\text{or}\quad
    \operatorname{2\delta\text{-}asdim}\, X = \asdim X - 1,
\]
where $\operatorname{R\text{-}asdim}\, X = f_X(R) - 1$ denotes the $R$-asymptotic
dimension of $X$.
\end{theorem*}

This result shows that the geometry of $X$ at the single scale $2\delta$ already
captures $\asdim X$ up to one. Combined with Theorem 1 for hyperbolic groups, which
pins down the exact value, this gives a complete picture of how the
hyperbolicity constant governs the multiplicity structure of asymptotic dimension
for hyperbolic groups.

In the last part of the paper we sharpen these estimates for hyperbolic spaces which
do not necessarily admit a geometric group action. In this generality the relevant
boundary invariant is metric rather than topological. We equip $\partial X$ with a
visual metric $\rho$ and we denote by $\dimN(\partial X,\rho)$ the Nagata (or
Assouad--Nagata) dimension of $(\partial X,\rho)$ in the sense of Lang and
Schlichenmaier \cite{LS}. Since any two visual metrics on $\partial X$ are
quasisymmetrically equivalent and the Nagata dimension is a quasisymmetric invariant,
$\dimN(\partial X,\rho)$ does not depend on the choice of $\rho$. One always has
$\dim\partial X\le\dimN(\partial X,\rho)$, and for compact metric spaces the
inequality may be strict.  Recall that $X$ is
\emph{visual} if every point of $X$ lies within uniformly bounded distance of a
geodesic ray starting at the base point.

\begin{theorem*}[see Theorem \ref{thm:spheres-nagata}]
Let $X$ be a proper visual geodesic metric space with $\delta$-slim geodesic triangles
and nonempty boundary, and let $\rho$ be a visual metric on $\partial X$. Then
\[
    \asdim\{S_n(e)\}\le\dimN(\partial X,\rho).
\]
Moreover, the common mesh of the covers of the spheres can be chosen to depend
affinely on the scale.
\end{theorem*}

The proof transfers Nagata covers of the boundary to the spheres. The boundary
scales that are needed decay exponentially with the radius of the sphere, and it is
precisely the single linear constant in the definition of the Nagata dimension that
makes the resulting mesh independent of the radius.

Combining Theorem 4 with Theorems 2 and 3 and with the lower bound behind Theorem 1,
we obtain the following sharp two-sided estimates.

\begin{theorem*}[see Theorem \ref{thm:sharp}]
Let $X$ be a proper visual geodesic metric space with $\delta$-slim geodesic triangles
and nonempty boundary, and let $\rho$ be a visual metric on $\partial X$. Then for
every $R>2\delta$,
\[
    \dim\partial X+1\ \le\ \operatorname{R\text{-}asdim}X\ \le\ \asdim X\ \le\
    \dimN(\partial X,\rho)+1,
\]
\[
    \dim\partial X\ \le\ \operatorname{2\delta\text{-}asdim}\{S_n(e)\}
    =\asdim\{S_n(e)\}\ \le\ \dimN(\partial X,\rho).
\]
In particular, if $\dimN(\partial X,\rho)=\dim\partial X$, then all these
inequalities are equalities.
\end{theorem*}

For hyperbolic groups, Buyalo and Lebedeva proved that the capacity dimension of the
boundary equals its topological dimension \cite{BL}. Hence the equality case of
Theorem 5 applies, and we obtain:

\begin{corollary*}[see Corollary~\ref{cor:groups}]
Let $G$ be an infinite hyperbolic group with Cayley graph $X$ admitting
$\delta$-slim geodesic triangles, and let $n=\asdim G$. Then
\[
    \operatorname{2\delta\text{-}asdim}\{S_k(e)\}=\asdim\{S_k(e)\}=\dim\partial G=n-1,
\]
and $\operatorname{R\text{-}asdim}X=n$ for every $R>2\delta$.
\end{corollary*}

Thus, for a hyperbolic group, the multiplicity at scales just above $2\delta$
determines exactly both the asymptotic dimension of the group and the uniform
asymptotic dimension of its spheres; for the spheres, the scale $2\delta$ itself
suffices. The visuality assumption in Theorems 4 and 5 cannot be omitted (see
Remark~\ref{rem:visual}).

The paper is organized as follows. Section~2 collects the necessary background on
hyperbolic groups, Gromov boundaries, visual metrics, asymptotic dimension and
Nagata dimension. Theorems 1, 2 and 3 are proved in Section~3, and Theorems 4 and 5
in Section~4.

\section{Preliminaries}
Let $G$ be an infinite finitely generated hyperbolic group. Let $X$ be its Cayley graph, with every edge of length one. $X$ is equipped with the path metric. Fix a vertex $e$ and a number $\delta\ge0$ such that every geodesic triangle in $X$ is $\delta$-slim: each side is contained in the closed $\delta$-neighbourhood of the other two sides.

For any metric space $Z$, write
\[
\overline B_R(z)=\{w\in Z:d(z,w)\le R\}.
\]
A cover $\UU$ of $Z$ is \emph{uniformly bounded} if there exists $D<\infty$ such that
\begin{equation}\label{eq:bounded}
d(a,b)\le D\qquad\text{whenever }a,b\in U\text{ and }U\in\UU.
\end{equation}

The mesh of a cover $\mathcal{U}$ is $\mesh(\mathcal{U})=\sup\limits_{U\in\mathcal{U}}\diam(U).$ The cover $\mathcal{U}$ is uniformly bounded if $\mesh(\mathcal{U})<\infty$.

\begin{definition}\label{def:f}
For $R\ge 0$,  and a cover $\mathcal{U}$ of a non-empty metric space $Z$, define
\[
\mult_R^Z(\UU)
=\sup_{z\in Z}\#\{U\in\UU:U\cap\overline B_R(z)\ne\varnothing\},
\qquad
f_Z(R)=\min_{\UU}\mult_R^Z(\UU),
\]
where the minimum ranges over all uniformly bounded covers of $Z$.
\end{definition}

The following is the definition of asymptotic dimension introduced by Gromov \cite{gromov}:
\begin{equation}\label{eq:asdimdef}
\asdim Z\le k
\quad\Longleftrightarrow\quad
\begin{gathered}
\text{for every }R\ge 0\text{ there is a $D_R$-uniformly bounded cover }\UU\\
\text{such that }\mult_R^Z(\UU)\le k+1.
\end{gathered}
\end{equation}

A hyperbolic group has finite asymptotic dimension. Put $n=\asdim G$; the Cayley graph $X$ has  asymptotic dimension $n$.

The boundary $\partial G$ of the proper hyperbolic graph $X$ can be represented by equivalence classes of unit-speed geodesic rays starting at $e$. Two rays are equivalent when their images have finite Hausdorff distance.   The Gromov product on $X$ is defined as
\[
(x\mid y)_e=\tfrac12\bigl(d(e,x)+d(e,y)-d(x,y)\bigr).
\]
For boundary points, use the convention
\begin{equation}\label{eq:boundaryproduct}
(\xi\mid\eta)_e
=\sup_{\substack{\gamma(\infty)=\xi\\\lambda(\infty)=\eta}}
\lim_{t\to\infty}(\gamma(t)\mid\lambda(t))_e
\end{equation}
where rays in this formula start at $e$. There is a visual metric $\rho$ on $\partial G$ and constants $\varepsilon>0$, sufficiently small with respect to $\delta$, and $A\ge1$ such that
\begin{equation}\label{eq:visual}
A^{-1}\exp\bigl(-\varepsilon(\xi\mid\eta)_e\bigr)\le\rho(\xi,\eta)\le A\exp\bigl(-\varepsilon(\xi\mid\eta)_e\bigr),
\end{equation}
with the convention $e^{-\infty}=0$. For more details, see \cite{BH}. Other standard conventions for the boundary product differ from \eqref{eq:boundaryproduct} by a bounded additive constant, which can be absorbed into $A$. In Section~3 only the upper bound in \eqref{eq:visual} is used; the lower bound is used in Section~4. We need no numerical estimates for $A$ or $\varepsilon$.

The following dimension results are also well established:
\begin{align}
\asdim G&=\dim\partial G+1,
&&\text{by Buyalo--Lebedeva \cite{BL}},\label{eq:BL}\\
\dim(Z\times[0,1])&=\dim Z+1,
&&\text{for nonempty finite-dimensional compact metric }Z.
\label{eq:productdimension}
\end{align}
(For the second see \cite{HW}.) These two results imply
\begin{equation}\label{eq:cylinderdim}
\dim(\partial G\times[0,1])=n.
\end{equation}

The following Lemma is an immediate consequence  of the results in \cite{bell} and \cite{anwz}.

\begin{lemma}\label{lem:elementary}
For $Z=X$, the minimum in Definition~\ref{def:f} is attained, $f_Z$ is nondecreasing, and
\[
1\le f_Z(R)\le n+1\qquad(R>0).
\]
Moreover, $\sup_{R>0}f_Z(R)=n+1$.
\end{lemma}

\begin{lemma}\label{lem:products}
Let $\gamma,\lambda$ be geodesic rays starting at $e$.
\begin{enumerate}[label=(\roman*)]
\item The function $(a,b)\mapsto(\gamma(a)\mid\lambda(b))_e$ is nondecreasing in each variable.
\item If $a,b\ge T$ and $d(\gamma(a),\lambda(b))\le C$, then, for $\xi=\gamma(\infty)$ and $\eta=\lambda(\infty)$,
\[
(\xi\mid\eta)_e\ge T-C/2,
\qquad \rho(\xi,\eta)\le A e^{-\varepsilon(T-C/2)}.
\]
\end{enumerate}
\end{lemma}

\begin{proof}
If $a'\ge a$, the triangle inequality gives
\[
d(\gamma(a'),\lambda(b))\le(a'-a)+d(\gamma(a),\lambda(b)).
\]
Subtracting this from $a'+b$ proves monotonicity in $a$. The other variable is identical. 

For (ii), since both rays start at $e$ and have unit speed, $d_X(e,\g(a))=a$ and $d_X(e,\lambda(b))=b$.  So
\[
(\gamma(a)\mid\lambda(b))_e
=\tfrac12\bigl(a+b-d(\gamma(a),\lambda(b))\bigr)\ge T-C/2.
\]

For every $t\ge \max\{a,b\}$ apply (i):
\[
(\g(t)\mid\lambda(t))_e\ge(\g(a)\mid\lambda(t))_e\ge(\g(a)\mid\lambda(b))_e.
\]
Consequently,
\[
(\g(t)\mid\lambda(t))_e\ge T-\frac C2 \qquad (t\ge\max\{a,b\}).
\]
Hence
\[
(\xi\mid\eta)_e\ge T-\frac C2.
\]
By the chosen visual metric, $\rho(\xi,\eta)\le Ae^{-\varepsilon(\xi\mid\eta)_e}$.  Since $\varepsilon>0$, the exponential decreases as the product increases, we get $\rho(\xi,\eta)\le A e^{-\varepsilon(T-C/2)}.$
\end{proof}

The following lemma records well known fellow-traveling estimates (see \cite{BH} and also \cite[Lemma 6.9(i)]{cava}). We include a proof to record the constants under our own conventions.

\begin{lemma}[Synchronous fellow travelling and boundary products]
\label{lem:fellow}
Let $X$ be a geodesic metric space with $\delta$-slim triangles,
and fix $e\in X$. Let $\partial_e X$ denote the set of
equivalence classes of unit-speed geodesic rays starting at $e$,
where two rays are equivalent if their images have finite
Hausdorff distance.

For two such rays $\gamma,\lambda$, put
\[
p(\gamma,\lambda)
=\lim_{t\to\infty}(\gamma(t)\mid\lambda(t))_e.
\]
This limit exists in $[0,\infty]$. For $\xi,\eta\in\partial_e X$,
define
\[
(\xi\mid\eta)_e
=\sup\bigl\{p(\alpha,\beta):
          \alpha\in\xi,\ \beta\in\eta\bigr\}.
\]
If $\gamma\in\xi$ and $\lambda\in\eta$, then:
\begin{enumerate}[label=(\roman*)]
\item If $\xi=\eta$, then
\[
d(\gamma(t),\lambda(t))\le 2\delta
\qquad\text{for every }t\ge0.
\]

\item
\[
p(\gamma,\lambda)
\le(\xi\mid\eta)_e
\le p(\gamma,\lambda)+2\delta.
\]

\item For every $t\ge0$,
\[
d(\gamma(t),\lambda(t))
\le 2\max\{0,t-(\xi\mid\eta)_e\}+8\delta.
\]
When $(\xi\mid\eta)_e=\infty$, the maximum in this formula
is understood to be zero.
\end{enumerate}
\end{lemma}

\begin{proof}
For $0\le s\le t$, the triangle inequality gives
\[
d(\gamma(t),\lambda(t))
\le 2(t-s)+d(\gamma(s),\lambda(s)).
\]
Consequently,
\[
(\gamma(t)\mid\lambda(t))_e
=t-\frac12d(\gamma(t),\lambda(t))
\ge
s-\frac12d(\gamma(s),\lambda(s))
=(\gamma(s)\mid\lambda(s))_e.
\]
Thus these products are nondecreasing and nonnegative,
so their limit exists in $[0,\infty]$.

Moreover, for any $a,b\in X$ and any point $v$ on
a geodesic segment $[a,b]$, adding the triangle
inequalities gives
\[
d(e,a)+d(e,b)
\le 2d(e,v)+d(a,b).
\]
Hence
\begin{equation}\label{eq:side-product-bound}
d(e,v)\ge(a\mid b)_e.
\end{equation}

\medskip
\noindent\emph{Proof of (1).}
Suppose $\xi=\eta$.
The images of $\gamma$ and $\lambda$ have finite
Hausdorff distance. Choose $H<\infty$ such that
for every $L\ge0$ there is $s\ge0$ with
\[
d(\gamma(L),\lambda(s))\le H.
\]
Since both rays start at $e$ and have unit speed,
$|L-s|\le H$. Therefore
\[
d(\gamma(L),\lambda(L))\le 2H,
\qquad
(\gamma(L)\mid\lambda(L))_e\ge L-H.
\]

Fix $t\ge0$ and choose $L>t$ so large that
\[
(\gamma(L)\mid\lambda(L))_e>t+\delta.
\]
Consider the geodesic triangle with sides
$\gamma|_{[0,L]}$, $\lambda|_{[0,L]}$, and a
geodesic segment joining $\gamma(L)$ to $\lambda(L)$.
For every point $v$ on the latter side,
\eqref{eq:side-product-bound} implies
\[
d(\gamma(t),v)
\ge d(e,v)-t>\delta.
\]
So by slimness, there is a point $\lambda(s)$
on the other side such that
\[
d(\gamma(t),\lambda(s))\le\delta.
\]
Again $|t-s|\le\delta$, and hence
\[
d(\gamma(t),\lambda(t))
\le d(\gamma(t),\lambda(s))+|s-t|
\le2\delta.
\]

\medskip
\noindent\emph{Proof of (2).}
It was shown above that the limit exists. 
The first inequality follows from the definition
of the boundary product.

Let $\alpha,\beta$ be any other rays from $e$
with endpoints $\xi,\eta$, respectively.
By (1),
\[
d(\gamma(t),\alpha(t))\le2\delta,
\qquad
d(\lambda(t),\beta(t))\le2\delta.
\]
Thus
\[
\bigl|
d(\gamma(t),\lambda(t))
-d(\alpha(t),\beta(t))
\bigr|\le4\delta.
\]
All four points have distance $t$ from $e$, so
\[
(\alpha(t)\mid\beta(t))_e
\le(\gamma(t)\mid\lambda(t))_e+2\delta.
\]
Passing to the limit gives
\[
p(\alpha,\beta)\le p(\gamma,\lambda)+2\delta.
\]
Taking the supremum over $\alpha,\beta$ proves
the second inequality. 
The above inequalities are interpreted in
$[0,\infty]$.

\medskip
\noindent\emph{Proof of (3).}
Fix $t\ge0$ and $L>t$, and put
\[
p_L=(\gamma(L)\mid\lambda(L))_e.
\]
Consider the same geodesic triangle as above.
If $0\le u\le t$ and $u<p_L-\delta$, then every
point $v$ of the connecting side satisfies
\[
d(\gamma(u),v)\ge p_L-u>\delta.
\]
Since the triangle is slim,  $\gamma(u)$ is within distance $\delta$ of
some $\lambda(u')$. But $|u-u'|\le\delta$, so
\begin{equation}\label{eq:initial-fellow-travel}
d(\gamma(u),\lambda(u))\le2\delta.
\end{equation}

Let $b=\min\{t,p_L\}$.
If $b\le\delta$, then
\[
d(\gamma(t),\lambda(t))
\le2t\le2(t-b)+2\delta.
\]
If $b>\delta$, choose $0\le u<b-\delta$.
Apply \eqref{eq:initial-fellow-travel} to get
\[
d(\gamma(t),\lambda(t))
\le2(t-u)+2\delta.
\]
Setting $u=b-\delta$ we get
\[
d(\gamma(t),\lambda(t))
\le2(t-b)+4\delta.
\]
In either case,
\[
d(\gamma(t),\lambda(t))
\le2\max\{0,t-p_L\}+4\delta.
\]
Letting $L\to\infty$, we get
\begin{equation}\label{eq:final}
d(\gamma(t),\lambda(t))
\le2\max\{0,t-p(\gamma,\lambda)\}+4\delta.
\end{equation}

If $(\xi\mid\eta)_e<\infty$, part (2) implies
\[
p(\gamma,\lambda)\ge(\xi\mid\eta)_e-2\delta,
\]
and therefore
\[
\max\{0,t-p(\gamma,\lambda)\}
\le
\max\{0,t-(\xi\mid\eta)_e\}+2\delta.
\]
By substituting above we get (3).

If $(\xi\mid\eta)_e=\infty$, part (2) forces
$p(\gamma,\lambda)=\infty$. The preceding
limit estimate then gives
$d(\gamma(t),\lambda(t))\le4\delta$.Substituting to \ref{eq:final} we get (3).
\end{proof}

\subsection{Topological dimension and Nagata dimension}

Throughout the paper $\dim$ denotes the topological covering dimension. The \emph{ordinary multiplicity} of a cover is the maximal number of its members containing a common point. For a compact metric space $Z$ we have $\dim Z\le m$ if and only if for every $\eta>0$ there is an open cover of $Z$ of mesh less than $\eta$ and ordinary multiplicity at most $m+1$; this follows from compactness and the Lebesgue number lemma (compare Lemma~\ref{lem:dimension} below). Topological dimension depends only on the topology of $Z$.  On the other hand, the following invariant depends on the metric.

\begin{definition}\label{def:nagata}
Let $(Z,\rho)$ be a nonempty metric space. We write $\dimN(Z,\rho)\le m$ if there is a constant $C>0$ such that, for every $s>0$, there is a cover $\mathcal W_s$ of $Z$ with
\[
\mesh_\rho\mathcal W_s\le Cs,
\]
such that every subset of $Z$ of diameter at most $s$ meets at most $m+1$ members of $\mathcal W_s$.
\end{definition}

This is the Nagata, or Assouad--Nagata, dimension of Lang and Schlichenmaier \cite{LS}. Replacing the test subsets of diameter at most $s$ by closed balls of radius $s$ gives the same dimension, with a possible change of $C$.
The Nagata dimension is invariant under quasi-symmetric homeomorphisms \cite{LS}, but not under arbitrary homeomorphisms. Since any two visual metrics on the boundary of a proper geodesic hyperbolic space are quasi-symmetrically equivalent \cite{BS}, the number $\dimN(\partial X,\rho)$ does not depend on the visual metric $\rho$.

We recall the standard inequality
\begin{equation}\label{eq:prop1}
    \dim Z \le \dim_{\mathrm N}(Z,\rho),
\end{equation}
valid for every metric space $(Z,\rho)$ (see
\cite[Proposition~2.2]{LS}). The above inequality may be strict even for compact metric space as shown by the example after Proposition 2.2 in \cite{LS}.

The \emph{capacity dimension} of Buyalo \cite{Buyalo}, denoted $\cdim Z$ is the following: $\cdim Z\le m$ if there are $C>0$ and $s_0>0$ such that, for every $0<s<s_0$, $Z$ has a cover of mesh at most $Cs$ such that every subset of diameter at most $s$ meets at most $m+1$ of its members. 

The above is the Nagata formulation of $\cdim$.  For the equivalence with the original definition see \cite{Buyalo}. For every bounded metric space $Z$ we have
\begin{equation}\label{eq:prop2}
\cdim Z=\dimN Z
\end{equation}
(see \cite[Proposition~3.2]{Buyalo}).

In particular equation~\ref{eq:prop2} applies to the boundary of a proper hyperbolic space with a visual metric, which is compact. Notice that neither metric dimension is identified with the topological dimension without additional hypotheses.

\section{Main Results}

\subsection{Optimal constants for hyperbolic groups}

Throughout this subsection, $X$ is a proper geodesic metric space in
which every geodesic triangle is $\delta$-slim, and  $e\in X$ is a fixed
base point.  Since $X$ is proper,  every point of the Gromov boundary
$\partial X$ is the endpoint of a geodesic ray starting at $e$
\cite[III.H.3.1--3.2]{BH}. So $\partial X$ may be described by
unit-speed rays from $e$ as in Section~2. We also fix a visual metric $\rho$
on $\partial X$ satisfying \eqref{eq:visual}.

\begin{lemma}\label{lem:rayspace}
Let $\RR$ be the space of all unit-speed geodesic rays from $e$, with uniform convergence on bounded intervals. Then $\RR$ is compact, the endpoint map
\[
q:\RR\to\partial X,\qquad q(\gamma)=\gamma(\infty),
\]
is continuous and surjective, and $q\times\mathrm{id}:\RR\times[0,1]\to\partial X\times[0,1]$ is closed. For every $T>0$, the evaluation map
\[
E_T(\gamma,u)=\gamma(T(1+u))
\]
is continuous.
\end{lemma}
\begin{proof}
We show that for any sequence of rays $\gamma_1,\gamma_2,\ldots \in \RR$ there is a subsequence that converges on every bounded interval.  For each such ray, $\g_i(0)=e$ and $d_X(\g_i(s),\g_i(t))=|s-t|$.  
Fix an interval $[0,k]$ and consider the restrictions of $\g_i :[0,k]\to X$. Then all their images lie in the closed ball $\overline{B}_k(e)$ since for $0\le t\le k$, we have $d_X(e,\g_i(t))=t\le k$. 
But $X$ is proper so $\overline{B}_k(e)$ is compact.  

Moreover,  since $d_X(\g_i(s),\g_i(t))=|s-t|$ for every $i$, then for any $a>0$, by choosing $|s-t|<a$ makes the image less than $a$ for all rays in the sequence. Hence the restricted rays are uniformly equicontinuous. Hence,  Arzel\`a--Ascoli gives a subsequence that converges uniformly in $[0,k]$.

In order to find a subsequence that converges uniformly on every interval $[0,k]$ we need to employ a diagonal argument.  
So find  a subsequence converging uniformly on $[0,1]$.  Find a subsequence of this that converges uniformly in $[0,2]$ and so on. 
By choosing a ray from the first subsequence say $\g_{i_1}$,  one from the second $\g_{i_2}$,  one from the third $\g_{i_3}$ and so on, we get a subsequence that converges uniformly on $[0,k]$ for every $k$.  The limits on overlapping intervals agree, so they define a new map 
$$\g:[0,\infty)\to X.$$ To show that $\g\in\RR$ we see that $\g(0)=e$ and for any $s,t\ge 0$ choose $k\ge \max\{s,t\}$. Passing to the limit of $d_X(\g_{i_j}(s),\g_{i_j}(t))=|s-t|$ gives $d_X(\g(s),\g(t))=|s-t|$. So $\g\in\RR$.  

The compact-open topology here is metrizable.  Therefore $\RR$ is compact. Notice that we never require uniform convergence on the whole $[0,\infty)$ interval.

The map $q$ is obviously surjective by the definition of the boundary. 

To prove continuity, suppose $\gamma_i\to\gamma$ uniformly on bounded intervals.  We need to show that for every $a>0$ there is $N$ such that for every $i\ge N$ we have $\rho(q(\gamma_i),q(\gamma))<a$. 
Choose $T>0$ such that $Ae^{-\varepsilon(T-1/2)}<a$. 
Such a $T$ exists since $Ae^{-\varepsilon(T-1/2)}\to 0$ as $T\to\infty$. 
With this $T$ fixed, choose $N$ large enough such that for all $i\ge N$ we have $d(\gamma_i(T),\gamma(T))<1$. 
Uniform convergence guarantees the existence of such an $N$.

Then, by Lemma \ref{lem:products}
\[
\rho(q(\gamma_i),q(\gamma))\le A e^{-\varepsilon(T-1/2)}<a.
\]
The product map is continuous from a compact space to a Hausdorff space, hence is closed.

Finally, if $(\gamma_i,u_i)\to(\gamma,u)$, then
\[
d(E_T(\gamma_i,u_i),E_T(\gamma,u))
\le T|u_i-u|+\sup_{0\le t\le2T}d(\gamma_i(t),\gamma(t)),
\]
which tends to zero.
\end{proof}

\begin{lemma}\label{lem:dimension}
Let $Y$ be a compact metric space. Suppose that, for every $\eta>0$, $Y$ has an open cover of ordinary multiplicity at most $m$ such that any two points of the same cover member have distance less than $\eta$. Then $\dim Y\le m-1$.
\end{lemma}
\begin{proof}
Let $\mathcal A$ be any finite open cover of $Y$. By the Lebesgue number lemma there is $\ell>0$ such that, for each $y\in Y$, the ball $B_\ell(y)$ is contained in some member of $\mathcal A$.  By hypothesis, we may choose a cover $\mathcal W$ of $Y$ with $\eta<\ell$.  Consequently,  for any $W\in {\mathcal W}$ we have $W\subseteq B_{\ell}(w)\subseteq A$ for some $A\in {\mathcal A}$.   Compactness of $Y$, permit us to choose finitely many members of ${\mathcal W}$ that still cover $Y$.  Let this cover be ${\mathcal V}$. Since removing members cannot increase multiplicity, we have that 
$\mult({\mathcal V})\le m$.  Hence  $\dim Y\le m-1$.
\end{proof}

\begin{lemma}\label{lem:boundary-cover}
Let $X$ be a geodesic metric space as above with $\partial X\neq\emptyset$. Let $R>2\delta$, and
let $\mathcal U$ be a cover of $X$ such that $\diam(U)\le D$ whenever
$U\in\mathcal U$, and $\operatorname{mult}_R(\mathcal U)\le m$.
Equip $Y=\partial X\times[0,1]$ with the metric
\[
  d_Y\bigl((\xi,u),(\eta,v)\bigr)=\max\{\rho(\xi,\eta),\,|u-v|\}.
\]
Fix $s$ with $2\delta<s<R$ and put $C=D+2s$. Then for every $T>0$ the
space $Y$ has an open cover of ordinary multiplicity at most $m$ whose
members have diameter at most
\[
  \omega(T)=\max\Bigl\{\frac{C}{T},\ A e^{-\varepsilon(T-C/2)}\Bigr\}.
\]
Consequently $\dim Y\le m-1$.
\end{lemma}

\begin{proof}
Fix $T>0$. For $(\gamma,u)\in\mathcal R_e\times[0,1]$ write
$E_T(\gamma,u)=\gamma\bigl(T(1+u)\bigr)$. For each $U\in\mathcal U$ put
\[
  W_U=\bigl\{(\xi,u)\in Y:\ \operatorname{dist}\bigl(E_T(\gamma,u),U\bigr)<s
  \ \text{for every } \gamma\in\mathcal R_e \text{ with } q(\gamma)=\xi\bigr\},
\]
where $\operatorname{dist}$ is the distance in $X$ from a point to a
subset. We show that the sets $W_U$ are open, cover $Y$, have ordinary
multiplicity at most $m$, and have diameter at most $\omega(T)$.

\smallskip\noindent\emph{Openness.}
The function $x\mapsto\operatorname{dist}(x,U)$ is $1$-Lipschitz, and
$E_T$ is continuous by Lemma \ref{lem:rayspace}. Hence
\[
  F_U=\bigl\{(\gamma,u)\in\mathcal R_e\times[0,1]:\
  \operatorname{dist}\bigl(E_T(\gamma,u),U\bigr)\ge s\bigr\}
\]
is closed in the compact space $\mathcal R_e\times[0,1]$, and so is
compact. Since $q\times\mathrm{id}$ is continuous (Lemma \ref{lem:rayspace}), the set
$(q\times\mathrm{id})(F_U)$ is compact, hence closed in $Y$. By
definition, $(\xi,u)\notin W_U$ if and only if some ray $\gamma$ with
$q(\gamma)=\xi$ satisfies $(\gamma,u)\in F_U$. Thus
\[
  W_U=Y\setminus(q\times\mathrm{id})(F_U)
\]
is open.

\smallskip\noindent\emph{Covering.}
Let $(\xi,u)\in Y$. Since $q$ is surjective, there is a ray $\gamma_0$
with $q(\gamma_0)=\xi$. Choose $U\in\mathcal U$ containing
$\gamma_0(T(1+u))$. If $\gamma$ is any ray with $q(\gamma)=\xi$, then
Lemma \ref{lem:fellow} gives
\[
  \operatorname{dist}\bigl(\gamma(T(1+u)),U\bigr)
  \le d\bigl(\gamma(T(1+u)),\gamma_0(T(1+u))\bigr)\le 2\delta<s .
\]
Hence $(\xi,u)\in W_U$.

\smallskip\noindent\emph{Multiplicity.}
Fix $(\xi,u)\in Y$, choose one ray $\gamma$ with $q(\gamma)=\xi$, and
put $x=\gamma(T(1+u))$. If $(\xi,u)\in W_U$, then
$\operatorname{dist}(x,U)<s<R$, so $U$ meets the closed ball $B_R(x)$.
Since $\operatorname{mult}_R(\mathcal U)\le m$, there are at most $m$
such $U$. Hence $(\xi,u)$ lies in at most $m$ of the sets $W_U$.
(Distinct $U$ may give the same $W_U$; this only lowers the count.)

\smallskip\noindent\emph{Size.}
Let $(\xi,u),(\eta,v)\in W_U$. Choose rays $\gamma,\lambda$ with
$q(\gamma)=\xi$ and $q(\lambda)=\eta$, and put $a=T(1+u)$ and
$b=T(1+v)$. By the definition of $W_U$ there are $z,z'\in U$ with
$d(\gamma(a),z)<s$ and $d(\lambda(b),z')<s$. Therefore
\[
  d\bigl(\gamma(a),\lambda(b)\bigr)<s+D+s=C .
\]
Since $d(e,\gamma(a))=a$ and $d(e,\lambda(b))=b$, the triangle
inequality gives
\[
  T|u-v|=|a-b|\le d\bigl(\gamma(a),\lambda(b)\bigr)<C,
\]
so $|u-v|<C/T$. Moreover $a,b\ge T$, so Lemma \ref{lem:products} (ii) gives
$\rho(\xi,\eta)\le A e^{-\varepsilon(T-C/2)}$. Hence
$d_Y\bigl((\xi,u),(\eta,v)\bigr)\le\omega(T)$.

\smallskip\noindent\emph{Conclusion.}
Discarding empty sets, $\{W_U:U\in\mathcal U\}$ is an open cover of $Y$
with the stated properties. Since $\omega(T)\to0$ as $T\to\infty$, for
every $\eta>0$ we may choose $T$ with $\omega(T)<\eta$. The space $Y$ is
compact, because $\partial X$ is compact for proper $X$. Lemma \ref{lem:dimension} now
gives $\dim Y\le m-1$.
\end{proof}

\begin{corollary}\label{cor:lower-bound}
Let $X$ be a proper geodesic metric space with $\delta$-slim triangles
and $\partial X\neq\emptyset$. Then for every $R>2\delta$,
\[
  f_X(R)\ \ge\ \dim\partial X+2 .
\]
In particular, if $\dim\partial X=\infty$, then no uniformly bounded
cover of $X$ has finite $R$-multiplicity for any $R>2\delta$.
\end{corollary}

\begin{proof}
Let $\mathcal U$ be a uniformly bounded cover with
$\operatorname{mult}_R(\mathcal U)=m<\infty$. By
Lemma~\ref{lem:boundary-cover}, $\dim(\partial X\times[0,1])\le m-1$.

If $\dim\partial X<\infty$, then \eqref{eq:productdimension} gives
$\dim(\partial X\times[0,1])=\dim\partial X+1$. Hence $m\ge\dim\partial X+2$.

If $\dim\partial X=\infty$, then $\partial X\times\{0\}$ is a closed
subset of $\partial X\times[0,1]$ homeomorphic to $\partial X$, so
$\dim(\partial X\times[0,1])=\infty$. This contradicts
$\dim(\partial X\times[0,1])\le m-1$.
\end{proof}

Now we are able to prove the main theorem for this subsection

\begin{theorem}\label{thm:main}
Let $G$ be an infinite hyperbolic group, let $X$ be its Cayley graph with $\delta$-slim triangles, and let $n=\asdim G$. Then
$f_X(R)=n+1$ for every $R>2\delta$. In particular, $f_X(2\delta+1)=n+1$.
\end{theorem}

\begin{proof}
The Cayley graph $X$ is proper and geodesic, and $\partial G\neq\emptyset$
since $G$ is infinite. By Buyalo--Lebedeva \cite{BL},
$\dim\partial G=n-1$. Corollary~\ref{cor:lower-bound} therefore gives
$f_X(R)\ge n+1$ for every $R>2\delta$, while Lemma \ref{lem:elementary} gives
$f_X(R)\le n+1$.
\end{proof}

\begin{corollary}
If $G$ is one-ended, then $f_X(R)\ge3\quad(R>2\delta)$.
If $\asdim G=2$ the inequality becomes equality.
\end{corollary}
\begin{proof}
The boundary of a one-ended hyperbolic group is connected and has more than one point, so its covering dimension is at least one. Equation~\eqref{eq:BL} gives $n\ge2$.  The result follows from Theorem~\ref{thm:main}.
\end{proof}

\begin{Rem}\label{rem:threshold}
The strict inequality $R>2\delta$ in
Theorem~\ref{thm:main} cannot in general be replaced by
$R\ge2\delta$. Indeed, the Cayley graph of a nontrivial
free group with its standard generators is an unbounded
tree, so $\delta=0$ and $\asdim X=1$. The singleton cover
has $0$-multiplicity one, hence
\[
f_X(0)=1<2=\asdim X+1.
\]
This shows that the endpoint may fail.  It does not establish
optimality of the coefficient $2$ when $\delta>0$.

On the other hand, every graph $X$ with edges of length one
satisfies
\[
f_X(R)\le2 \qquad (0\le R<1/2).
\]
To see this, cover $X$ by the closed stars
$
U_v=\overline B_{1/2}(v),
$
where $v$ ranges over the vertices. This cover has mesh
at most one. If $p$ lies on an edge with endpoints $u,v$,
then every other vertex $w$ satisfies $d(p,w)\ge1$.
If $\overline B_R(p)$ meets $U_w$, then
\[
d(p,w)\le R+\tfrac12<1,
\]
so $w\in\{u,v\}$. A ball centred at a vertex meets only
that vertex's star. Thus the cover has $R$-multiplicity
at most two.

Consequently, if $X$ is a unit-edge Cayley graph of a
hyperbolic group with $n=\asdim G\ge2$, then
\[
r_X:=\inf\{R\ge0:f_X(R)=n+1\}
\]
satisfies
\[
\frac12\le r_X\le2\delta.
\]
The lower bound follows from the star cover, and the upper
bound follows from Theorem~\ref{thm:main}. 
\end{Rem}

\subsection{General hyperbolic spaces}

Let $\{X_i\}$ be a family of metric spaces and $R\ge 0$.  We define
$$F_{\{X_i\}}(R)=\min\left\{m\ge 1 :  
\begin{gathered}
\text{there is } D<\infty \ \forall i \text{ there exist }\mathcal{U}_i \text{ covering } X_i\\
\mesh\mathcal{U}_i\le D,  \mult_R^{X_i}(\mathcal{U}_i)\le m
\end{gathered}
\right\}$$
where $m$ is a positive integer. If no such $m$ exists, set $F_{\{X_i\}}(R)=\infty$.

\begin{definition}
Let $\{X_i\}$ be a family of metric spaces and $R\ge 0$. Define $$R\text{-}\asdim\{X_i\}= F_{\{X_i\}}(R)-1.$$
\end{definition}
Notice that in the above definition, $D$ may depend on $R$ but it does not depend on $i$.

Let $X$ be a  metric space.  Fix $e\in X$ and let $S_n=\{x\in X: d(e,x)=n\}$. 
We consider the collection of its spheres $\{S_n : n\in\mathbb{N}\}$ as a family of metric spaces with the induced metric from $X$.

\begin{lemma}\label{lemma}
Let $X$ be a $\delta$-hyperbolic geodesic metric space. Then $$\operatorname{ 2\delta -asdim} \{S_n\} = \operatorname{ asdim} \{S_n\}.$$
\end{lemma}
\begin{proof}
Monotonicity and the definition of uniform asymptotic dimension imply that
$$F_{\{S_n\}}(2\delta)-1\le \asdim\{S_n\}.$$
If the left hand side is infinite, equality holds.

Otherwise,  let $k=F_{\{S_n\}}(2\delta)-1$.  Then there is a $D<\infty$ such that every $S_j$ has a cover $\mathcal{U}_j$ with $\mesh\mathcal{U}_j\le D$ and $\mult_{2\delta}^{S_j}\le k+1$. Choose an integer $R>0$ with $R>2\delta$.  

For $n<3R$, cover $S_n$ by a single set $S_n$.  Its diameter is at most $6R$.

For $n\ge 3R$, set $\lambda=n-2R$ and for each $U\in\mathcal{U}_{\lambda}$ define
$$U^*(S_n)=\left\{ z\in S_n: 
\begin{gathered}
\text{there exist a geodesic } \gamma:[0,n]\to X,\\
\gamma(0)=e, \gamma(n)=z, \gamma(\lambda)\in U
\end{gathered}
\right\}.$$ 
Let $\mathcal{V}_R=\{U^*(S_n): n\in \mathbb{N}\}$.  Then $\mathcal{V}_R$ is a cover of $\{S_n\}$ 
since a geodesic from $e$ to $z$ meets $S_{\lambda}$ and so it belongs to some $U\in\mathcal{U}_{\lambda}$.  Therefore, $z\in U^*(S_n)$. Observe also that $\mesh\mathcal{V}_R\le \max\{6R, D+4R\}$,  independent of $n$. 

Finally, suppose that $y\in S_n$ with $n\ge 3R$ and that the closed ball of radius $R$ in $S_n$ meets $U^*_1(S_n),\ldots, U^*_q(S_n)$, distinct.  Choose $z_i\in U^*_i$ with $d(y,z_i)\le R$.  For each $i$, choose a geodesic $\gamma_i$ from $e$ to $z_i$ and set $w_i=\gamma_i(\lambda)\in U_i$. Fix a geodesic $\beta$ from $e$ to $y$ and let $x=\beta(\lambda)\in S_{\lambda}$. 

We claim that $d(x,w_i)\le 2\delta$ for every $i$.  
For every point $v$ on the side $[y,z_i]$ of the  geodesic triangle $e,y,z_i$ we have $2n=d(e,y)+d(e,z_i)\le 2d(e,v)+d(y,z_i)$ and since $d(y,z_i)\le R$ then $d(e,v)\ge n-R/2$. But $d(e,x)=\lambda=n-2R$, so $d(x,v)\ge d(e,v)-d(e,x)\ge 3R/2>\delta$. 

Thus $x$ cannot be within $\delta$ distance of the side $[y,z_i]$.  
But, by $\delta$ slimness, $x$ is within distance $\delta$ of some $w_i'$ on $\gamma_i$.  
By the triangle inequality we get $|d(e,w_i')-\lambda|\le \delta$. Since $w'_i$ and $w_i$ lie in the same geodesic, $d(w_i,w_i')\le \delta$, consequently $d(x,w_i)\le d(x,w_i')+d(w_i',w_i)\le 2\delta$ which proves the claim.

Hence,  each source member $U_1,\ldots, U_q$ intersects the ball $\overline{B}^{S_{\lambda}}_{2\delta}(x)$ and their number is at most $k+1$. So $\mult_R^{S_n}(\mathcal{V}_n)\le k+1$. So 
$\asdim\{S_n\}\le k$. 

Since the construction works  for arbitrarily large integers $R$,  monotonicity gives the required 
covers at every scale. 
\end{proof}

\subsubsection{A Buyalo-Lebedeva analogue theorem for geodesic metric spaces}

\begin{definition}
Let $X$ be an unbounded connected metric space and let $R, M > 0$.
\begin{enumerate}
\item[(i)] We say that $X$ is \textit{$(R,M)$-one-ended} if $X$ is one-ended and for every element $x \in X$ the subset $X \setminus B_{R}(x)$ contains exactly one connected component of diameter greater than $M$.
\item[(ii)] We say that $X$ \textit{uniformly one-ended} if for every $R>0$ there exists $M>0$ such that $X$ is $(R,M)$-one-ended.
\end{enumerate}
\end{definition}

In \cite{bd} it was shown the following.

\begin{theorem*}[Asymptotic Hurewicz Theorem \cite{bd}]
Let $f:X\to Y$ be a Lipschitz map of a geodesic metric space to a metric space. Suppose that for every $R>0$, $\{f^{-1}(B_R(y))\}_{y\in Y}$ satisfies the inequality $\asdim\le n$ uniformly. Then $\asdim X\le \asdim Y +n$.
\end{theorem*}

The following theorem resembles the Buyalo-Lebedeva theorem.

\begin{theorem}\label{thm2.1}
Let $X$ be a geodesic metric space. Let $e \in X$. Then $$\operatorname{ asdim} \{S_n(e)\} \leq \operatorname{ asdim} X \leq \operatorname{ asdim} \{S_n(e)\} +1 
$$
Both bounds are sharp, even in the uniformly one-ended case.
\end{theorem}
\begin{proof}  Since every cover of $X$ can be seen as a cover for every $S_n$, we observe that $\operatorname{ asdim} \{S_n\} \leq \operatorname{ asdim} X$.
If $\asdim\{S_n\}=\infty$ there is nothing to prove.

Let $m=\operatorname{ asdim} \{S_n(e)\}$. We consider the following map $f:X \to \mathbb{R}$, $f(x)=d(x,e)$. Observe that $f$ is a 1-Lipschitz map, and that $\operatorname{asdim} \mathbb{R}=1$.

For every
$L>0$, the following family, $\left\{f^{-1}(B_L(y)):y\in [0,\infty] \right\}$, is exactly the family of annuli in $X$ with thickness $2L$ and center $e$. 
We shall show that all those annuli have asymptotic dimension at most m, uniformly in $y$.

For every $n\ge 0$ let $A_n=\{x\in X : n\le d(e,x) \le n+2L\}$. We will construct a uniformly bounded cover of $\{A_n\}$.

Let $R>0$, and $R_1 >10(R+L)$. Then there exists a collection of $D_{R_1}$-uniformly bounded covers $\mathcal {U} (S_n)$ of $\{S_n\}$ whose $R_1$-multiplicity is at most $m+1$.

For every $n<R$, cover $A_n$ by $A_n$. These covers have multiplicity 1 and 
$$\diam A_n\le 2(n+2L)\le 2R+4L.$$ 

For every $n \geq R $ and every $ U\in \mathcal U (S_n)$, we define  
\begin{equation}
U^\star (A_n)= \left\{ x^\star \in A_{n} :
\begin{gathered} 
\text{there exists a geodesic } \gamma:[0,d(e,x^*)]\to X\\
\text{with } \gamma(0)=e, \gamma(d(e,x^*))=x^*,  \text{ and } \gamma(n)\in U
\end{gathered}\right\}   
\end{equation}

We set $\mathcal U^{n}_{R} =\{ U^\star (A_n) \mid  U \in \mathcal U (S_n)   \} $. 
Since every $x^*\in A_n$ admits a geodesic from $e$ to $x^*$ and its point at distance $n$ from $e$ belongs to some member of $\mathcal U(S_n)$,   $\mathcal U^{n}_{R}$ covers $A_n$. 

If $x^*,y^*\in U^*(S_n)$ and $x,y$ are the corresponding points in $U$ then $d(x^*,x)\le 2L$, $d(y^*,y)\le 2L$, so $d(x^*,y^*)\le D_{R_1}+4L$. Hence, $\operatorname{ mesh} \mathcal U^n_R \leq  \max\{2R+4L, D_{R_1} +4L\}$. 
 
We claim that the $R-$multiplicity of those covers is at most $m+1$. 
 Assume that there are $U^\star (S_{n})_0, \dots , U^\star (S_{n})_\lambda,$ intersected by an $R$-ball, $B_R (x)$ centered at $x\in A_n$. Then there are $x^\star_i \in U^\star (S_{n})_i$ such that $d(x^\star_i , x)\leq R$.  For each $i$, let geodesics from $e$ to $x_i^*$, with corresponding points $x_i\in U$.
Consider a geodesic from $e$ to $x$, and let $z$ be the point of intersection of the geodesic with $S_{n}$. Then we have that $d(z,x_i)\leq R+4L<R_1$, so $U_0, \dots , U_\lambda,$ are intersected by a $(R+4L)$-ball, thus $\lambda \leq m$.

We need to show that the family
$\{f^{-1}(B_\ell(t)):t\ge0\}$ has asymptotic dimension
at most $m$ uniformly.  To see that  fix $\ell>0$ and choose $L=\ell+1$. Intersect each member of $U^*(A_n)$ with $f^{-1}(B_{\ell}(t))$ and discard empty intersection. Neither mesh nor $R$-multiplicity increases. The mesh bound may depend on $\ell$ and $R$ but not on $t$. Hence,   by the Asymptotic Hurewicz Theorem, we have that 
$\operatorname{ asdim} X \leq \operatorname{ asdim} \{S_n\} +1$. 
\end{proof}

The reader might ask whether the previous bounds are sharp. They both are.

For the upper bound, consider $X=\mathbb{R}$, with the usual metric. We have that $\asdim \mathbb{R}=1$, while $\operatorname{ asdim} \{S_n(e)\}= 0$ (since spheres in $\mathbb{R}$ are just two points).

For the lower bound, we consider $X$ to be just a bounded geodesic metric space. Then $\asdim X = \operatorname{ asdim} \{S_n(e)\}= 0$.

We can further ask whether the previous bounds are \emph{sharp} for \emph{one-ended metric spaces}. We will need the following (see \cite{BD08})
\begin{theorem*}[Infinite union theorem]
Let $Y = \bigcup_{i} Z_i$ be a metric space such that $\asdim Z_i \leq n$ for all $i$,
uniformly. Suppose that for every $r > 0$
there exists $W_r \subseteq Y$ with $\asdim W_r \leq n$ such that the
family $\{Z_i \setminus W_r\}$ is $r$-disjoint.
Then $\asdim Y \leq n$.
\end{theorem*}

For the upper bound,  consider the Euclidean space.  Then $\asdim\mathbb{R}^2=2$, the complements of the balls are connected and its concentric circles have uniform asymptotic dimension one since the shorter-arc metric on every circle is between the chord metric and $\pi/2$ times the chord metric, so the usual interval covers work uniformly around the circles.

For the lower bound consider the following.

Start with a vertex $e$ at height $0$ and at each height $h=2^n$, $n\ge 0$ put a path $P_h$ with vertices $v_{h,j}$ and $-h\le j\le h$, $j\in \Z$. Every horizontal edge has length $1$.  Join $e$ to the three vertices at height 1 by an edge of length $1$ and between heights $h$ and $2h$ join each vertex $v_{2h,j}$ to the lower vertex $v_{h,\pi(j)}$, $\pi(j)=\trunc(j/2)$ by an edge of length $h$.  Give the geometric graph $Y$ its path metric 
 

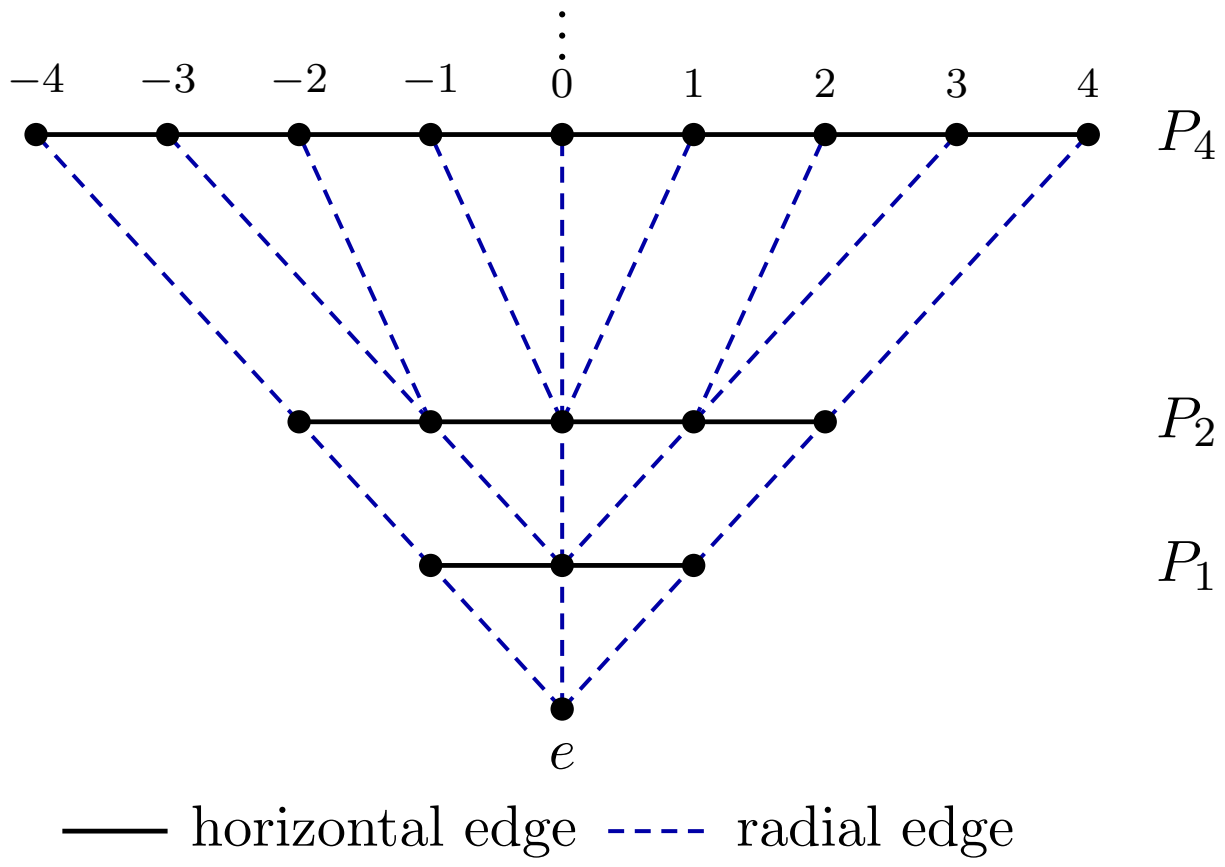
\begin{figure}[htbp]
\centering
\begin{tikzpicture}[
    x=0.87cm, y=0.95cm,
    vertex/.style={circle, fill=black, inner sep=1.55pt},
    horizontal/.style={black, line width=0.9pt},
    radial/.style={blue!65!black, densely dashed, line width=0.75pt},
    every node/.style={font=\small}
]

\coordinate (origin) at (0,0);
\foreach \h in {1,2,4}{
    \foreach \j in {-\h,...,\h}{
        \coordinate (v-\h-\j) at (\j,\h);
    }
}

\foreach \j in {-1,0,1}{
    \draw[radial] (origin) -- (v-1-\j);
}

\foreach \h/\upper in {1/2,2/4}{
    \foreach \j in {-\upper,...,\upper}{
        \pgfmathtruncatemacro{\parentindex}
            {sign(\j)*floor(abs(\j)/2)}
        \draw[radial]
            (v-\h-\parentindex) -- (v-\upper-\j);
    }
}

\foreach \h in {1,2,4}{
    \draw[horizontal] (v-\h--\h) -- (v-\h-\h);
}

\node[vertex,label=below:{$e$}] at (origin) {};
\foreach \h in {1,2,4}{
    \foreach \j in {-\h,...,\h}{
        \node[vertex] at (v-\h-\j) {};
    }
    \node[anchor=west] at (4.35,\h) {$P_{\h}$};
}
\foreach \j in {-4,...,4}{
    \node[above=3pt,font=\scriptsize] at (v-4-\j) {$\j$};
}

\node at (0,4.80) {$\vdots$};

\draw[horizontal] (-3.8,-0.85) -- (-3.0,-0.85)
    node[right,black] {horizontal edge};
\draw[radial] (0.35,-0.85) -- (1.15,-0.85)
    node[right,black] {radial edge};

\end{tikzpicture}
\caption{The first three levels of the proper, uniformly one-ended
graph $Y$. The vertices of $P_h$, from left to right, are
$v_{h,-h},\ldots,v_{h,h}$. Each horizontal edge has length $1$.
Each radial edge from $P_h$ to $P_{2h}$ has length $h$, and the
three edges incident to $e$ have length $1$. The construction
continues at heights $8,16,\ldots$.}
\label{fig:proper-dyadic-graph}
\end{figure}

Define $H,J: Y\to \mathbb{R}$ by $H(v_{h,j})=h$, $J(v_{h,j})=j$ and $H(e)=J(e)=0$. Extend them linearly along every edge.  Both maps are $1$-Lipschitz. 

The sphere family has asymptotic dimension at least one.  Indeed, every vertex of $P_h$ belongs to $S_h(e)$ and so $S_h(e)$ contains the chain $v_{h,-h},v_{v,-h+1},\ldots, v_{h,h}$ whose points are at distance $1$ and the two endpoints are at distance $2h$.  Now if $\asdim\{S_n\}=0$ then all spheres  admit covers of closed radius $1$ with multiplicity $1$ and common mesh bound $D$.  So this means that consecutive vertices of $P_h$ must all lie in the same cover member which is a contradiction for $2h>D$.

Put $A=\{e\}\cup\bigcup_{n\ge0}P_{2^n}$. We claim that
$\asdim A\le1$. Indeed, for every $R>0$, choose a dyadic height
$h_0>2R$ and cover all levels up to $h_0$, together with $e$,
by one bounded set. The remaining levels are pairwise at distance
greater than $2R$ and are at distance greater than $2R$ from this
set, by the height function. Since they are isometric intervals,
they admit uniformly bounded covers of $R$-multiplicity at most
two. Combining these covers proves the claim.

Now $Y$ is the union of $A$ and the radial edges, which are
isometric intervals. For every $r>0$, the closed $2r$-neighbourhood
of $A$ has asymptotic dimension at most one, since it lies at
bounded distance from $A$. Outside this neighbourhood the radial
edges are $r$-disjoint, since every path between distinct radial
edge interiors passes through $A$. The infinite union theorem
\cite{BD08} gives $\asdim Y\le1$. The reverse inequality follows
from the existence of an isometric ray.

It remains to prove uniform one-endedness. Fix $B=B_r(x)$.
All increasing radial rays have tails in one unbounded component
$C$ of $Y\setminus B$: any two such rays are joined by $P_h$ at
every dyadic height $h>H(x)+r$.

We first observe that if $e\notin C$, then $d(e,x)\le2r$.
Indeed, both extreme rays must meet $B$, since otherwise one of
them joins $e$ to $C$. If they meet $B$ at times $s$ and $t$,
their horizontal coordinates are $s$ and $-t$. Hence
$s+t\le2r$, and $d(e,x)\le\min\{s,t\}+r\le2r$.

Let $y\notin B\cup C$ lie on a radial edge. On a radial ray
through $y$, the portion after $y$ must meet $B$ at some $v$,
since its tail belongs to $C$. If $e\in C$, the portion before
$y$ also meets $B$, at some $u$. Thus $y$ lies on a geodesic
between $u,v\in B$, and $d(x,y)\le r+d(u,v)\le3r$.
If $e\notin C$, put $a=d(e,y)$. Since $d(e,x)\le2r$ and
$d(e,v)\le3r$, the routes through $e$ and through $v$ give
\[
    d(x,y)\le\min\{2r+a,\,4r-a\}\le3r.
\]

Finally, every point of a horizontal edge is within $1/2$ of a
radial vertex. If its distance from $x$ exceeds $3r+1$, that
vertex is more than $3r$ from $x$ and hence belongs to $C$;
the intervening half-edge misses $B$. Therefore every component
other than $C$ lies in $\overline B_{3r+1}(x)$ and has diameter
at most $6r+2$, independently of $x$. Thus $Y$ is uniformly
one-ended.

\subsubsection{Estimates for geodesic hyperbolic spaces}

We now show
\begin{theorem}\label{thm:2delta}
Let $X$ be a geodesic $\delta$-hyperbolic metric space. Then $$\operatorname{ 2\delta-asdim} X= \operatorname{ asdim} X \text{ or } \operatorname{ asdim} X -1 
$$
\end{theorem}
\begin{proof} Obviously, $\operatorname{ 2\delta-asdim} X \leq \operatorname{ asdim} X$.
By Theorem \ref{thm2.1} we have 

$$ \operatorname{ asdim} X \leq \operatorname{ asdim} \{S_n\} +1. 
$$
By Lemma \ref{lemma} we have that $\operatorname{ 2\delta -asdim} \{S_n\} = \operatorname{ asdim} \{S_n\}$, so we obtain
$$ \operatorname{ asdim} X \leq \operatorname{2\delta- asdim} \{S_n\} +1. 
$$
But $ \operatorname{2\delta- asdim} \{S_n\} \leq \operatorname{2\delta- asdim} X $, thus $$ \operatorname{2\delta- asdim} X \leq \operatorname{ asdim} X \leq \operatorname{2\delta- asdim} X +1. $$
\end{proof}

\section{Sharp estimates for visual hyperbolic spaces}

Throughout this section, $X$ is a geodesic metric space in which every geodesic triangle is $\delta$-slim, $e\in X$ is a fixed base point, and $\partial X\neq\emptyset$. As in Section~3.1, the boundary $\partial X$ is described by unit-speed geodesic rays starting at $e$, the boundary product is given by \eqref{eq:boundaryproduct}, and $\rho$ is a visual metric on $\partial X$ satisfying \eqref{eq:visual}. The spheres $S_n=S_n(e)$ and the invariant $\operatorname{R\text{-}asdim}\{S_n\}$ are as in Section~3.2.

\begin{definition}
We say that $X$ is \emph{visual} if there is $V<\infty$ such that for every $x\in X$ there are a geodesic ray $\gamma$ starting at $e$ and $u\ge0$ with $d(x,\gamma(u))\le V$.
\end{definition}

This is the usual formulation of visuality for proper geodesic hyperbolic spaces (see \cite{BS}). Roughly speaking, it excludes large regions of $X$ which do not lead to the boundary.

\subsection{Spheres and the Nagata dimension of the boundary}

\begin{lemma}\label{lem:choice}
Suppose that $X$ is visual with constant $V$, and let $H=2V$. Then for each $x\in S_n$ we can choose  a geodesic ray $\gamma_x$ starting at $e$ with
\[
d(x,\gamma_x(n))\le H.
\]
Define $\phi_n:S_n\to \partial X$ by $\phi_n(x)=\gamma_x(\infty)$.
If $x,y\in S_n$ and $d(x,y)\le R$, then
\begin{equation}\label{eq:forward}
\rho(\phi_n(x),\phi_n(y))\le A\exp\Bigl[-\varepsilon\Bigl(n-\frac{R+2H}{2}\Bigr)\Bigr].
\end{equation}
\end{lemma}
\begin{proof}
By visuality there are a ray $\gamma_x$ from $e$ and $u\ge0$ with $d(x,\gamma_x(u))\le V$. Since $d(e,x)=n$ and $d(e,\gamma_x(u))=u$, we have $|u-n|\le V$, so $d(x,\gamma_x(n))\le2V=H$. We fix such a choice for every point of every sphere.

If $d(x,y)\le R$, then $d(\gamma_x(n),\gamma_y(n))\le R+2H$, and Lemma~\ref{lem:products}(ii), applied with $a=b=T=n$ and $C=R+2H$, gives
\[
(\phi_n(x)\mid\phi_n(y))_e\ge n-\frac{R+2H}{2}
\]
and \eqref{eq:forward}. Neither continuity nor injectivity of $\phi_n$ is needed.
\end{proof}

Now it is known that for an infinite hyperbolic group its Cayley graph $X$ is an unbounded proper geodesic hyperbolic space. The action of $G$ by left translations
is cobounded, since it is transitive on vertices and every
point of $X$ lies within distance $1/2$ of a vertex.
Hence $X$ is visual by \cite[Section~12.3, p.~156]{BS}. Consequently, the above lemma applies to every infinite hyperbolic group.

\begin{theorem}\label{thm:spheres-nagata}
Let $X$ be a visual geodesic metric space with $\delta$-slim triangles and nonempty boundary, and let $\rho$ be a visual metric on $\partial X$. Then
\[
\asdim\{S_n\}\le\dimN(\partial X,\rho).
\]
\end{theorem}
\begin{proof}
If $\dimN(\partial X,\rho)=\infty$ there is nothing to prove. Otherwise assume that  $\dim_N(\partial X,\rho)\le m$ with constant $C\ge1$. Fix $R>0$, and for every $n$ put
\[
s_n=2A\exp\Bigl[-\varepsilon\Bigl(n-\frac{R+2H}{2}\Bigr)\Bigr]>0.
\]
Let $\mathcal W_n$ be a cover of $\partial X$ as in Definition~\ref{def:nagata} for the scale $s_n$, that is, $\mesh_\rho\mathcal W_n\le Cs_n$ and every subset of $\partial X$ of diameter at most $s_n$ meets at most $m+1$ members of $\mathcal W_n$. With $\phi_n$ as in Lemma~\ref{lem:choice} we define
\[
\mathcal V_n=\{\phi_n^{-1}(W):W\in\mathcal W_n\},
\]
discarding empty sets and repetitions. Since $\mathcal W_n$ covers $\partial X$, $\mathcal V_n$ covers $S_n$.

\smallskip\noindent\emph{Multiplicity.}
Let $x\in S_n$ and let $B$ be the closed ball of radius $R$ in $S_n$ centred at $x$. By \eqref{eq:forward}, $\phi_n(B)$ lies in the closed $\rho$-ball of radius $s_n/2$ centred at $\phi_n(x)$, so $\diam_\rho\phi_n(B)\le s_n$. Every member of $\mathcal V_n$ meeting $B$ is of the form $\phi_n^{-1}(W)$ with $W$ meeting $\phi_n(B)$, and there are at most $m+1$ such $W$. Hence $\mult_R^{S_n}(\mathcal V_n)\le m+1$.

\smallskip\noindent\emph{Mesh.}
Let $x,y\in\phi_n^{-1}(W)$ and put $\xi=\phi_n(x)$, $\eta=\phi_n(y)$. If $\xi\ne\eta$, then by \eqref{eq:visual}
\[
A^{-1}e^{-\varepsilon(\xi\mid\eta)_e}\le\rho(\xi,\eta)\le Cs_n,
\]
and taking logarithms we obtain
\begin{equation}\label{eq:productbelow}
(\xi\mid\eta)_e\ge n-B_R,\qquad\text{where }B_R=\frac{R+2H}{2}+\frac{\log(2A^2C)}{\varepsilon}.
\end{equation}
If $\xi=\eta$ then $(\xi\mid\eta)_e=\infty$ and \eqref{eq:productbelow} holds trivially. Since $A,C\ge1$ we have $B_R\ge0$, so $\max\{0,n-(\xi\mid\eta)_e\}\le B_R$. Lemmas~\ref{lem:choice} and \ref{lem:fellow} now give
\begin{align*}
d(x,y)&\le d(x,\gamma_x(n))+d(\gamma_x(n),\gamma_y(n))+d(\gamma_y(n),y)\\
&\le2H+2\max\{0,n-(\xi\mid\eta)_e\}+8\delta\\
&\le2H+2B_R+8\delta=D(R).
\end{align*}
This bound does not depend on $n$. Since $R>0$ was arbitrary, $\asdim\{S_n\}\le m$.
\end{proof}

\begin{Rem}
Notice that the above proof shows in particular that if $\dimN(\partial X,\rho)\le m$ with constant $C\ge1$, then for every $R>0$ every sphere $S_n$ admits a cover of $R$-multiplicity at most $m+1$, and these covers have common mesh at most
\begin{equation}\label{eq:control}
D(R)=R+4H+\frac{2}{\varepsilon}\log(2A^2C)+8\delta,
\end{equation}
where $H$ is the constant of Lemma~\ref{lem:choice} and $A,\varepsilon$ are the constants of \eqref{eq:visual}.
\end{Rem}

\begin{Rem}
The boundary scales $s_n$ decay exponentially with $n$. The single constant $C$ in Definition~\ref{def:nagata} ensures that taking logarithms in the mesh estimate introduces only the fixed additive quantity $\varepsilon^{-1}\log C$. Arbitrarily fine covers of the boundary, which is all that topological dimension provides, do not give this uniform control. This is the point at which the Nagata dimension enters the proof. Notice also that \eqref{eq:control} is an affine function of $R$, so the proof actually gives uniform control of the sphere family in the sense of asymptotic Assouad--Nagata dimension.
\end{Rem}

\subsection{Sharp estimates}

\begin{theorem}\label{thm:sharp}
Let $X$ be a proper visual geodesic metric space with $\delta$-slim triangles and nonempty boundary, and let $\rho$ be a visual metric on $\partial X$. Then for every $R>2\delta$,
\begin{equation}\label{eq:sharpX}
\dim\partial X+1\ \le\ \operatorname{R\text{-}asdim}X\ \le\ \asdim X\ \le\ \dimN(\partial X,\rho)+1,
\end{equation}
\begin{equation}\label{eq:sharpS}
\dim\partial X\ \le\ \operatorname{2\delta\text{-}asdim}\{S_n\}=\asdim\{S_n\}\ \le\ \dimN(\partial X,\rho),
\end{equation}
and moreover $\dim\partial X\le\operatorname{2\delta\text{-}asdim}X$. In particular, if $\dimN(\partial X,\rho)=\dim\partial X$, then
\[
\operatorname{R\text{-}asdim}X=\asdim X=\dim\partial X+1\quad(R>2\delta),
\]
\[
\operatorname{2\delta\text{-}asdim}\{S_n\}=\asdim\{S_n\}=\dim\partial X.
\]
\end{theorem}
\begin{proof}
Let $R>2\delta$. By Corollary~\ref{cor:lower-bound}, $f_X(R)\ge\dim\partial X+2$, that is, $\operatorname{R\text{-}asdim}X\ge\dim\partial X+1$. Since $\mult_R(\mathcal U)$ is nondecreasing in $R$, so is $f_X$, and therefore $\operatorname{R\text{-}asdim}X\le\sup_{R'>0}f_X(R')-1=\asdim X$. By Theorem~\ref{thm2.1} and Theorem~\ref{thm:spheres-nagata},
\[
\asdim X\le\asdim\{S_n\}+1\le\dimN(\partial X,\rho)+1.
\]
This proves \eqref{eq:sharpX}.

By Lemma~\ref{lemma}, $\operatorname{2\delta\text{-}asdim}\{S_n\}=\asdim\{S_n\}$. By Theorem~\ref{thm2.1} and \eqref{eq:sharpX},
\[
\asdim\{S_n\}\ge\asdim X-1\ge\dim\partial X,
\]
and the upper bound in \eqref{eq:sharpS} is Theorem~\ref{thm:spheres-nagata}. Finally, by Theorem~\ref{thm:2delta}, $\operatorname{2\delta\text{-}asdim}X\ge\asdim X-1\ge\dim\partial X$.

If $\dimN(\partial X,\rho)=\dim\partial X$, the two ends of \eqref{eq:sharpX} and of \eqref{eq:sharpS} coincide, and all the inequalities are equalities.
\end{proof}

By equation~\ref{eq:prop2}, the upper bound $\asdim X\le\dimN(\partial X,\rho)+1$ is the same as Buyalo's bound $\asdim X\le\cdim\partial X+1$ \cite{Buyalo}.

\begin{corollary}\label{cor:groups}
Let $G$ be an infinite hyperbolic group, let $X$ be its Cayley graph with $\delta$-slim triangles, and let $n=\asdim G$. Then
\[
\operatorname{2\delta\text{-}asdim}\{S_k(e)\}=\asdim\{S_k(e)\}=\dim\partial G=n-1,
\]
$\operatorname{R\text{-}asdim}X=n$ for every $R>2\delta$, and $\operatorname{2\delta\text{-}asdim}X\in\{n-1,n\}$.
\end{corollary}
\begin{proof}
The Cayley graph $X$ is proper and geodesic, $\partial G\ne\emptyset$ since $G$ is infinite, and $X$ is visual. 
The boundary $\partial G$ is compact, and Buyalo and Lebedeva proved that its capacity dimension with respect to a visual metric equals its topological dimension \cite{BL}. 
By equation~\ref{eq:prop2}, $\dimN(\partial G,\rho)=\cdim(\partial G,\rho)=\dim\partial G$. So the equality case of Theorem~\ref{thm:sharp} applies, and \eqref{eq:BL} gives $\dim\partial G+1=n$. The last assertion is Theorem~\ref{thm:2delta}.
\end{proof}

In particular, Corollary~\ref{cor:groups} gives a second proof of Theorem~\ref{thm:main}.

\begin{Rem}\label{rem:visual}
The visuality assumption in Theorems~\ref{thm:spheres-nagata} and \ref{thm:sharp} cannot be omitted. Let $\mathbb H^2$ be the hyperbolic plane and let $\Delta_k\subset\mathbb H^2$ be a closed disc of radius $k$. Start with a ray $\gamma=[0,\infty)$ and, for every integer $k\ge1$, glue a boundary point of $\Delta_k$ to $\gamma(k)$. The resulting space $X$ is proper and geodesic. It is tree-graded with pieces that are segments and convex subsets of $\mathbb H^2$, so its geodesic triangles are $\delta$-slim, with $\delta$ the slimness constant of $\mathbb H^2$. Every path leaving $\Delta_k$ returns through the gluing point, so $\Delta_k$ is isometrically embedded in $X$. The boundary $\partial X$ is a single point, so $\dim\partial X=\dimN\partial X=0$, and $X$ is not visual.

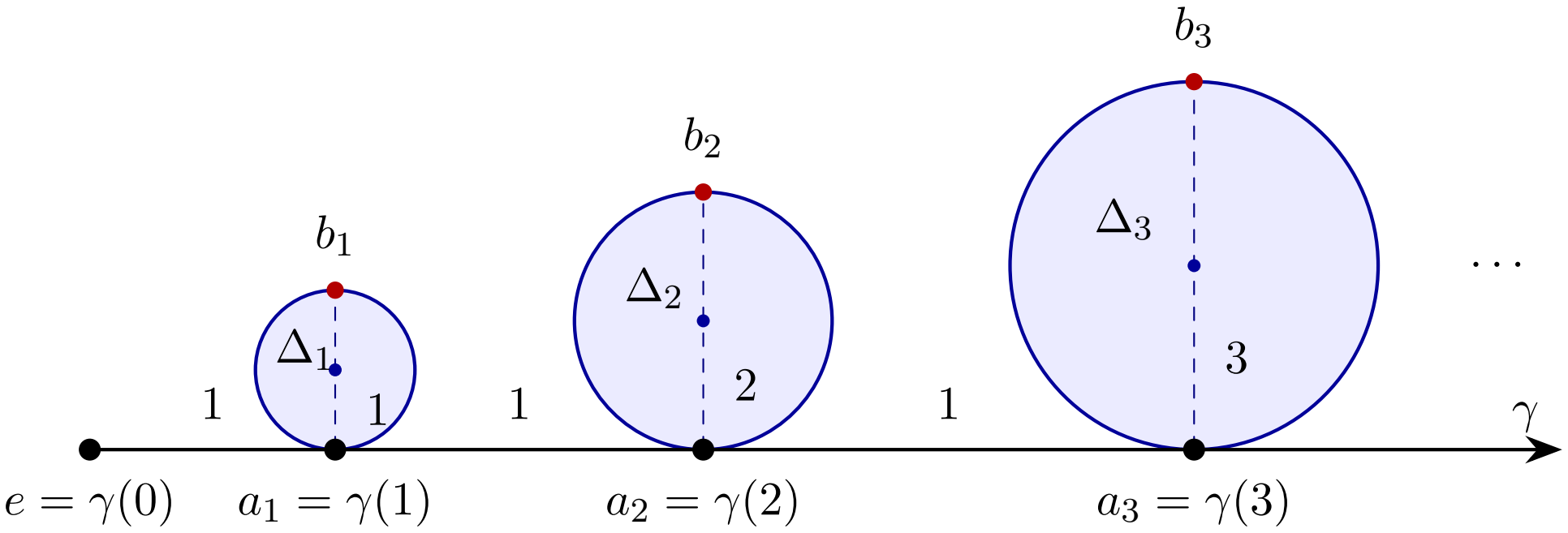
\begin{tikzpicture}[
    line cap=round,
    line join=round,
    disc/.style={
        draw=blue!60!black,
        fill=blue!8,
        thick
    },
    vertex/.style={
        circle,
        fill=black,
        inner sep=1.8pt
    },
    every node/.style={font=\small}
]

\coordinate (e)  at (0,0);
\coordinate (a1) at (2,0);
\coordinate (a2) at (5,0);
\coordinate (a3) at (9,0);

\foreach \k/\xx/\rr in {1/2/0.65,2/5/1.05,3/9/1.50}{

    \coordinate (c\k) at (\xx,\rr);
    \coordinate (b\k) at (\xx,{2*\rr});

    \draw[disc] (c\k) circle[radius=\rr cm];

    \draw[dashed,blue!50!black]
        (a\k) -- (b\k);

    \fill[blue!60!black] (c\k) circle[radius=1.5pt];

    \node at ({\xx-0.38*\rr},{1.25*\rr})
        {$\Delta_{\k}$};

    \path (a\k) -- (c\k)
        node[midway,right=3pt] {$\k$};

    \fill[red!70!black] (b\k) circle[radius=2pt];
    \node[above=4pt] at (b\k) {$b_{\k}$};
}

\draw[thick,-{Stealth[length=3mm]}]
    (e) -- (12,0);

\node[vertex,label=below:{$e=\gamma(0)$}] at (e) {};

\foreach \k in {1,2,3}{
    \node[
        vertex,
        label=below:{$a_{\k}=\gamma(\k)$}
    ] at (a\k) {};
}

\path (e)  -- (a1) node[midway,above=3pt] {$1$};
\path (a1) -- (a2) node[midway,above=3pt] {$1$};
\path (a2) -- (a3) node[midway,above=3pt] {$1$};

\node[above] at (11.7,0) {$\gamma$};
\node at (11.5,1.5) {$\cdots$};

\node[align=center,text width=12cm] at (6,-1.65) {
    Each $\Delta_k$ is a closed hyperbolic disc of radius $k$,
    attached only at $a_k$.\\[3pt]
    The dashed diameter has length $2k$, so
    $d_X(b_k,\gamma)=2k$.\\[3pt]
    \textit{Schematic drawing; distances are intrinsic.}
};

\end{tikzpicture}

We claim that $f_X(R)\ge3$ for every $R>0$, so $\asdim X\ge2>\dimN\partial X+1$. Let $\mathcal U$ be a cover of $X$ with mesh at most $D$ and $\mult_R(\mathcal U)\le2$. Choose $k$ so large that $\Delta_k$ is homeomorphic to a square whose opposite sides lie at distance greater than $D$ from each other. Since $\Delta_k$ is compact, it is covered by finitely many closed balls of radius $R$, so only finitely many members of $\mathcal U$ meet $\Delta_k$. The closures of their traces on $\Delta_k$ form a finite closed cover of the square by sets of diameter at most $D$, none of which meets two opposite sides. By the Lebesgue covering theorem \cite{HW}, some point $z\in\Delta_k$ lies in three of these closures. Then the closed ball of radius $R$ centred at $z$ meets three members of $\mathcal U$, a contradiction.
\end{Rem}

\bigskip

\centerline{AI statement}
LLMs were used as an auxiliary tool to test candidate examples, to check the arguments and references,  and to improve the exposition. All results and proofs were developed and verified by the authors, who take full responsibility for the content of this paper.

\begin{flushleft}
Department of Mathematics, University of the Aegean,  Karlovassi 832 00 Samos, Greece.\\
\textit{E-mail address}: vmet@aegean.gr
\end{flushleft}

\begin{flushleft}
Department of Mathematics, University of the Aegean, Karlovassi 832 00 Samos, Greece.\\
\textit{E-mail address}: ptselekidis@aegean.gr
\end{flushleft}


\begin{thebibliography}{99}


\bibitem{anwz} G. Arzhantseva, G. A. Niblo, N. Wright and J. Zhang,  \emph{A characterization for asymptotic dimension growth}, Algebr.  Geom. Topol. 18 (2018), 493–524.


\bibitem{bell} G. C. Bell,  \emph{Growth of the asymptotic dimension function for groups} (2005),  \href{https://arxiv.org/abs/math/0504577}{arXiv:math/0504577}.



\bibitem{bd} G. C. Bell and A.  Dranishnikov, \emph{A Hurewicz-type theorem for asymptotic dimension
and applications to geometric group theory}, Trans. Amer. Math. Soc. 358 (2006), no.~11, 4749--4764.


\bibitem{BD08} G. Bell and A.  Dranishnikov. {\em Asymptotic dimension}. Topology
Appl., 155 (2008),  no. 12, 1265-1296.


\bibitem{BH}
M.~R.~Bridson and A.~Haefliger,
\emph{Metric Spaces of Non-Positive Curvature},
Grundlehren der mathematischen Wissenschaften, vol.~319,
Springer, 1999, Chapter~III.H.

\bibitem{Buyalo}
S. V. ~Buyalo,
\emph{Asymptotic dimension of a hyperbolic space and the capacity dimension of its boundary at infinity},   Algebra i Analiz 17 (2005), no. 2, 70–95; translation in
St. Petersburg Math. J. 17 (2006), no. 2, 267–283,  
\href{https://arxiv.org/abs/math/0505427}{arXiv:math/0505427}.

\bibitem{BS}
S. V. ~Buyalo and V.~Schroeder,
\emph{Elements of Asymptotic Geometry},
EMS Monographs in Mathematics, European Mathematical Society, Z\"urich, 2007.


\bibitem{BL}
S. V. ~Buyalo and N.  D. ~Lebedeva,
\emph{Dimensions of locally and asymptotically self-similar spaces},
Algebra i Analiz 19 (2007), no. 1, 60–92; translation in
St. Petersburg Math. J. 19 (2008), no. 1, 45–65, 
\href{https://arxiv.org/abs/math/0509433}{arXiv:math/0509433}.

\bibitem{cava}
N.~Cavallucci, \emph{Ahlfors regular conformal dimension and Gromov-Hausdorff convergenence}, Rev.  Mat.  Iberoam. \textbf{41} (2025), 339--364.

\bibitem{HW}
W.~Hurewicz and H.~Wallman,
\emph{Dimension Theory}, Princeton Mathematical Series, vol.~4,
Princeton University Press, 1941.



\bibitem{LS}
U.~Lang and T.~Schlichenmaier,
\emph{Nagata dimension, quasisymmetric embeddings, and Lipschitz extensions},
 Int. Math. Res. Not. 2005, no. 58, 3625–3655. 
\href{https://arxiv.org/abs/math/0410048}{arXiv:math/0410048}.



\bibitem{gromov} M.Gromov, {\em Asymptotic invariants of infinite groups}, in Geometric Group Theory, v.
2, 1-295, London Math. Soc. Lecture Note Ser., vol. 182, Cambridge Univ. Press, Cambridge,
1993.



\bibitem{Yu} Guoliang Yu, {\em The Novikov conjecture for groups with finite asymptotic dimension},  Ann. of Math. (2) 147 (1998), no. 2, 325–355. 



\end{thebibliography}
\end{document}